\documentclass[12pt]{amsart}
\usepackage{amsmath}
\usepackage{amsfonts}
\usepackage{amssymb}
\usepackage{amscd}
\usepackage{mathtools}
\usepackage{amsxtra}
\usepackage{amsthm}
\usepackage{graphicx}
\usepackage[abbrev,alphabetic]{amsrefs}
\RequirePackage[dvipsnames,usenames]{color}
\usepackage{soul,xcolor}
\setstcolor{red}
\usepackage{stmaryrd}
\usepackage{booktabs}
\usepackage{multirow}
\usepackage{soul}
\newtagform{tiny}{\tiny(}{)}

\usepackage{mathtools}
\usepackage{hyperref}
\usepackage[margin=1.25in]{geometry}
\usepackage{mathrsfs}

\usepackage{amsthm}
\usepackage{comment}
\usepackage[all,cmtip]{xy}
\usepackage{tikz-cd}
\usetikzlibrary{cd}

\tikzcdset{
  cells={font=\everymath\expandafter{\the\everymath\displaystyle}},
}

\usepackage[all]{xy}

\usepackage{cleveref}

\makeatletter
\def\@tocline#1#2#3#4#5#6#7{\relax
  \ifnum #1>\c@tocdepth % then omit
  \else
    \par \addpenalty\@secpenalty\addvspace{#2}%
    \begingroup \hyphenpenalty\@M
    \@ifempty{#4}{%
      \@tempdima\csname r@tocindent\number#1\endcsname\relax
    }{%
      \@tempdima#4\relax
    }%
    \parindent\z@ \leftskip#3\relax \advance\leftskip\@tempdima\relax
    \rightskip\@pnumwidth plus4em \parfillskip-\@pnumwidth
    #5\leavevmode\hskip-\@tempdima
      \ifcase #1
       \or\or \hskip 1em \or \hskip 2em \else \hskip 3em \fi%
      #6\nobreak\relax
    \hfill\hbox to\@pnumwidth{\@tocpagenum{#7}}\par% <---- \dotfill -> \hfill
    \nobreak
    \endgroup
  \fi}
\makeatother

\newcommand{\cO}{\mcalO}

\newcommand{\sO}{\mathscr{O}}

\newcommand{\red}{\mathrm{red}}
\newcommand{\perf}{\mathrm{perf}}

\newcommand{\Proj}{\mathrm{Proj}}

\makeatletter
\DeclareRobustCommand{\graded}{%
    \@ifnextchar\bgroup{\graded@with}{\ensuremath{\mathrm{gr}}}%
}
\newcommand{\graded@with}[1]{\ensuremath{#1\mathrm{-gr}}}
\makeatother

\DeclareMathOperator{\pfd}{pfd}

\makeatletter
\DeclareRobustCommand{\comp}[1]{%
    \@ifnextchar\bgroup{\comp@with{#1}}{\comp@without{#1}}%
}
\newcommand{\comp@with}[2]{\Lambda_{#1}(#2)}
\newcommand{\comp@without}[1]{\ensuremath{#1\mathrm{-comp}}}
\makeatother

\def\var{\overline}

\DeclareMathOperator{\Spec}{Spec}

\DeclareMathOperator{\Hom}{Hom}

\theoremstyle{plain}
\newtheorem{theorem}{Theorem}[section]

\newtheorem{proposition}[theorem]{Proposition}

\newtheorem{lemma}[theorem]{Lemma}

\newtheorem{corollary}[theorem]{Corollary}

\newtheorem*{claim*}{Claim}

\newtheorem{theoremA}{Theorem}

\theoremstyle{definition}
\newtheorem{definition}[theorem]{Definition}

\newtheorem{example}[theorem]{Example}

\newtheorem*{setup*}{Setup}

\theoremstyle{remark}

\theoremstyle{plain}

\numberwithin{equation}{section}



\crefname{theorem}{Theorem}{Theorems}
\crefname{proposition}{Proposition}{Propositions}
\crefname{lemma}{Lemma}{Lemmas}
\crefname{corollary}{Corollary}{Corollaries}
\crefname{conjecture}{Conjecture}{Conjectures}
\crefname{claim}{Claim}{Claims}
\crefname{notation}{Notation}{Notations}
\crefname{remark}{Remark}{Remarks}
\crefname{example}{Example}{Examples}
\crefname{definition}{Definition}{Definitions}
\crefname{construction}{Construction}{Constructions}

\usepackage{mymacros_common_Ryo, mymacros_english_paper_Ryo}

\title[Birational descent of perfectoid purity]{Birational descent of perfectoid purity}
\author{Ryo Ishizuka}
\address{Institute of Science Tokyo, Tokyo 152-8551, Japan}
\email{ishizuka.r.ac@m.titech.ac.jp}

\author{Joe Waldron}
\address{Department of Mathematics, Michigan State University, East Lansing, MI, USA}
\email{waldro51@msu.edu}

\author{Shou Yoshikawa}
\address{Institute of Science Tokyo, Tokyo 152-8551, Japan}
\email{yoshikawa.s.9fe9@m.isct.ac.jp}



\begin{document}

\begin{abstract}
    We study lim-perfectoid splitting for projective schemes over Witt vectors. We prove that it is invariant under crepant birational morphisms between flat families of normal Gorenstein surfaces, provided that higher direct images of the structure sheaf vanish. As applications, we show that every projective lift of a smooth weak del Pezzo surface is lim-perfectoid split and construct such lifts for certain K3 surfaces.
\end{abstract}

\maketitle

\tableofcontents

\setcounter{tocdepth}{1}

\section{Introduction}
Splitting conditions provide a connection between singularities and cohomological properties of projective varieties.
In positive characteristic, Frobenius splitting is a fundamental example: a splitting of the Frobenius morphism on the structure sheaf imposes strong restrictions on cohomology and yields Kodaira-type vanishing \cite{MR85}.
Perfectoid purity and lim-perfectoid purity, introduced in \cite{bhatt2024Perfectoid}, provide mixed characteristic analogues of Frobenius purity.
Their global counterparts lead to splitting conditions for projective schemes in mixed characteristic and to the question of how these conditions interact with positivity and birational geometry.

In this paper, we study lim-perfectoid splitting for projective schemes over Witt vectors.
Let $k$ be an algebraically closed field of characteristic $p>0$.
For a projective $W(k)$-scheme $X$, write $\mfrakX=\widehat X$ for its $p$-adic completion, and let $\pi_{\mfrakX}\colon\mfrakX^{\pfd}\to\mfrakX$ denote its perfectization in the sense of \cite[Definition~4.1.4]{bhatt2025Aspects}.
We call $X$ \emph{lim-perfectoid split} if the natural morphism
\[
\eta_{\mfrakX}\colon
\mcalO_{\mfrakX}\to
R(\pi_{\mfrakX})_*\mcalO_{\mfrakX^{\pfd}}
\]
admits a retraction in the derived $p$-complete category of quasi-coherent $\mcalO_{\mfrakX}$-modules (\cites{bhatt2025Aspects,IY26}).
%Explicitly, it is a (\(p\)-completed) filtered colimit of morphisms $\mcalO_{\mfrakX}\to\mcalM_\lambda$ admitting retractions.

One motivation for studying this condition is its relation to vanishing theorems.
Bhatt established a Kodaira-type vanishing theorem for lim-perfectoid split projective schemes with mild singularities \cite[Proposition~11.2.16]{bhatt2025Aspects}.
Furthermore, Akizuki--Nakano-type vanishing holds on smooth lim-perfectoid split projective schemes \cite[Corollary~7.9]{IY-HT}.
Thus constructions of lim-perfectoid split schemes provide geometric settings in which these vanishing theorems hold.

Our main results concern the behavior of lim-perfectoid splitting under crepant birational morphisms and its applications to relative surfaces.
Crepant morphisms preserve the canonical divisor and occur naturally in the passage between smooth surfaces and their singular projective models.
It is therefore natural to ask whether lim-perfectoid splitting is preserved under such morphisms.
Our first main result gives an affirmative answer in relative dimension two under a cohomological hypothesis.
\begin{theoremA}[{\Cref{birational-descent}}]
\label{intro:birational-descent}
Let $\pi\colon Y\to X$ be a proper crepant birational morphism between integral flat projective $W(k)$-schemes.
Suppose that the closed fibers $X_k$ and $Y_k$ are normal Gorenstein surfaces and that the natural morphism $\mcalO_X\to R\pi_*\mcalO_Y$ is an isomorphism.
Then $X$ is lim-perfectoid split if and only if $Y$ is lim-perfectoid split.
\end{theoremA}
This result allows us to study lim-perfectoid splitting on different crepant models of the same surface.
In particular, it extends the scope of constructions based on complete-intersection models to smooth surfaces with more general projective geometry. A key reason we work with lim-perfectoid splitting (rather than perfectoid splitting) is the functoriality of the perfectization when comparing these models.

Our first application concerns weak del Pezzo surfaces.
Recall that a smooth projective surface is weak del Pezzo if its anticanonical divisor is nef and big.
Their anticanonical models connect their geometry with that of del Pezzo surfaces with rational double points.
We prove that lim-perfectoid splitting holds uniformly for all their projective lifts.
\begin{theoremA}[\Cref{weak-dp}]
\label{intro:weak-dP}
Every flat projective $W(k)$-lift of a smooth weak del Pezzo surface over $k$ is lim-perfectoid split.
\end{theoremA}
\noindent
We note that smooth weak del Pezzo surfaces in positive characteristic need not be quasi-$F$-split.
For example, the characteristic-two Du Val del Pezzo surface of type $7A_1$ in \cite[Remark~6.9~(1)]{KTTWYY-II} is not quasi-$F$-split.
Its minimal resolution is a smooth weak del Pezzo surface which is not quasi-$F$-split either, by \cite[Proposition~3.46]{KTTWYY-I}.
Thus \Cref{intro:weak-dP} applies even when quasi-$F$-splitting fails on the special fiber.

Our second application concerns K3 surfaces.
\begin{theoremA}[\Cref{thm:K3-Cartier-CI-lift}]
\label{intro:K3}
Let \(\var X\) be a K3 surface of finite Artin--Mazur height, and let \(\var{\mu}\colon\var X\to\var Y\) be a crepant resolution of a normal projective surface.
Suppose that $\var Y$ has an ample line bundle $\var H$ whose full section ring
\[
R(\var Y,\var H)
\defeq \bigoplus_{n\geq0}H^0(\var Y,\var H^{\otimes n})
\]
is a homogeneous complete intersection over $k$.
%, with positively graded variables.
Then the following hold.
\begin{enumerate}
\item If $\var X$ is ordinary, its canonical lift is lim-perfectoid split.
\item If $p>2$, there exists a flat projective $W(k)$-lift $X$ of $\var X$ that is lim-perfectoid split.
%and for which restriction induces an isomorphism $\operatorname{Pic}(X)\simeq\operatorname{Pic}(\var X)$.
\end{enumerate}
\end{theoremA}
As an application of \Cref{intro:K3}, Kummer surfaces associated with principally polarized abelian surfaces over $k$ of characteristic $p>2$ and of $p$-rank at least one admit lim-perfectoid split $W(k)$-lifts (\Cref{Kummer}).
Furthermore, this theorem yields lim-perfectoid split K3 lifts for which no section ring associated with a relatively ample line bundle is a homogeneous complete intersection (\Cref{ex:double-plane-non-ci}).
In such a case it is not currently possible to determine lim-perfectoid splitting via the inversion of adjunction for complete intersections (\cite{bhatt2024Perfectoid}) to the ample section ring of these smooth lifts.

\subsection*{Acknowledgments}
This work was started while we attended the conference `\(p\)-adic and Characteristic \(p\) Methods in Algebraic Geometry' at EPFL and `the Summer Research Institute in Algebraic Geometry' at Colorado State University in 2025. We are very grateful to the organizers for these opportunities and for their hospitality.

The first-named author was supported by JSPS KAKENHI Grant number 24KJ1085.
The second-named author was supported by NSF CAREER Grant DMS \#2440240, NSF Grant DMS \#2401279, and the Simons Foundation Gift ID \#850684.
The third-named author was supported by JSPS KAKENHI Grant number JP24K16889.

\medskip
\noindent\textbf{Use of generative AI.}
The proof of \Cref{thm:exceptional-fiber-connectivity} and the constructions in \Cref{ex:non-BCM-RDP-del-Pezzo-lift} and \Cref{ex:double-plane-non-ci} were developed primarily by ChatGPT through interactions with the authors.
ChatGPT was also used to assist with the exposition, to identify relevant references, and to help identify errors.  {The second author acknowledges a grant of access through OpenAI's ChatGPT for academic researchers program. }
The authors have verified the correctness of all mathematical content in this paper independently of ChatGPT.

\section{Lim-perfectoid splitting}

\subsection{Global splittings for formal schemes}

Let \((V,\mfrakm)\) be a complete Noetherian local ring equipped with a normalized dualizing complex $\omega_V^\bullet$, and let \(\mfrakX\) be a quasi-compact separated noetherian \(\mfrakm\)-adic formal scheme over $V$, with structure morphism \(f \colon \mfrakX \to \Spf(V)\).
We denote by $\mcalD_{\qcoh}(\mfrakX)$ the stable presentable \(\infty\)-category of \(\mfrakm\)-complete quasi-coherent complexes on \(\mfrakX\).
Thus, if \(\{\mcalM_i\}_{i \in I}\) is a filtered diagram in \(\mcalD_{\qcoh}(\mfrakX)\), then its colimit is computed by
\[
\colim^{\wedge}_{i \in I}
\mcalM_i
\simeq
L\Lambda_\mfrakm 
\left(
\colim_{i \in I}
\mcalM_i
\right),
\]
where the colimit on the right-hand side is taken in \(\mcalD(\mfrakX_{\Zar}, \mcalO_{\mfrakX})\).
Similarly, the tensor product in \(\mcalD_{\qcoh}(\mfrakX)\) is given by
\[
\mcalM\widehat\otimes_{\mcalO_{\mfrakX}}^{\mathbf L}\mcalN
\defeq 
L\Lambda_\mfrakm 
\left(
\mcalM\otimes_{\mcalO_{\mfrakX}}^{\mathbf L}\mcalN
\right),
\]
where the derived tensor product on the right-hand side is taken in \(\mcalD(\mfrakX_{\Zar}, \mcalO_{\mfrakX})\).

For \(\mcalM\in\mcalD_{\qcoh}(\mfrakX)\), we write
\[
R\Gamma_{\mfrakm}(\mfrakX,\mcalM)
\defeq 
R\Gamma_{\mfrakm}
R\Gamma(\mfrakX,\mcalM)
\]
and
\[
H^i_{\mfrakm}(\mfrakX,\mcalM)
\defeq 
H^i
R\Gamma_{\mfrakm}(\mfrakX,\mcalM).
\]

\begin{lemma}
\label{lem:compact-objects-p-complete-formal}
Let \(\mfrakX\) be a quasi-compact separated noetherian \(\mfrakm\)-adic formal scheme.
Then \(\mcalD_{\qcoh}(\mfrakX)\) is compactly generated.
Moreover, every compact object of \(\mcalD_{\qcoh}(\mfrakX)\) is perfect as an \(\mcalO_{\mfrakX}\)-complex.
\end{lemma}

\begin{proof}
    This follows from \cite{AlonsoAxiomatic2008}.  The beginning of \cite[Subsection 6.6]{AlonsoAxiomatic2008} identifies an equivalence \(\mcalD_{\mathrm{qct}}(\mfrakX)\simeq \mcalD_{\qcoh}(\mfrakX)\), where \(\mcalD_{\mathrm{qct}}(\mfrakX)\) denotes the derived category of complexes with quasi-coherent \(\mfrakm\)-power-torsion cohomology.  The claims about compact objects are \cite[Proposition 6.12, Proposition 6.14]{AlonsoAxiomatic2008}.  Since perfect torsion complexes are already derived \(\mfrakm\)-complete,
the equivalence fixes these objects.
\end{proof}

\begin{definition}
    We say that a morphism $u:M\to N$ in $\mcalD_{\qcoh}(\mfrakX)$ is:
    \begin{enumerate}
        \item \emph{split} if it admits a retraction $N\to M$.
        \item \emph{ind-split} or \emph{pure} if there exists a filtered $\infty$-category $I$ and a diagram $\{u_i:M\to N_i\}_{i\in I}$ in the undercategory $\mcalD_{\qcoh}(\mfrakX)_{M/}$ such that every $u_i$ is split and $u\simeq\colim_{i\in I} u_i$.   
    \end{enumerate}
\end{definition}

The terminology pure is more commonly used in commutative algebra, where it is equivalent to a module homomorphism being universally injective.  In fact, for modules over a complete Noetherian local ring, it is a familiar fact that splitting and purity are equivalent under suitable finiteness hypotheses on the source, see e.g. \cite[Lemma 2.2.3]{DattaEpsteinTucker} (see also \Cref{FormalIndSplitCriterion}).  In the next few results we show that similar Matlis duality arguments apply in our global proper setting, given that the base is complete.  We also prove a cohomological injectivity criterion which will be used later.  

We first record an elementary categorical observation.

\begin{lemma}
\label{lem:left-factor-of-ind-split}
Let \(\mcalC\) be a compactly generated stable presentable \(\infty\)-category, and let $M\xrightarrow{u}N\xrightarrow{v}P$ be morphisms in \(\mcalC\).
If \(v\circ u\) is ind-split, then \(u\) is ind-split.
\end{lemma}

\begin{proof}
Write \(v\circ u\) as a filtered colimit of split morphisms \(w_i\colon M\to P_i\) in \(\mcalC_{M/}\).
Set \(N_i\defeq N\times_P P_i\), with the induced morphism \(M\to N_i\).
A retraction of \(w_i\), composed with \(N_i\to P_i\), retracts \(M\to N_i\).
Since filtered colimits commute with finite limits in a stable presentable category, \(\colim_i N_i\simeq N\times_P P\simeq N\).
This equivalence respects the maps from \(M\), so \(u\) is ind-split.
\end{proof}

\begin{lemma}
\label{lem:formal-supported-cohomology-filtered-colimits-2}
The functor $\Phi_{\mfrakX}\colon \mcalD_{\qcoh}(\mfrakX) \to \mcalD(V)$ defined by
\[
\Phi_{\mfrakX}(\mcalM)
\defeq 
R\Gamma_{\mfrakm}
\left(
\mfrakX,
\mcalM
\widehat\otimes_{\mcalO_{\mfrakX}}^{\mathbf L}
\omega_{\mfrakX}^{\bullet}
\right)
\]
commutes with filtered colimits, where $\omega_{\mathfrak{X}}^\bullet=f^\#\omega_V^\bullet$.
Consequently, so does the functor
\[
\mcalM
\longmapsto
H^0_{\mfrakm}
\left(
\mfrakX,
\mcalM
\widehat\otimes_{\mcalO_{\mfrakX}}^{\mathbf L}
\omega_{\mfrakX}^{\bullet}
\right).
\]
\end{lemma}

\begin{proof}
Choose a finite affine open covering $\mfrakX=\bigcup_{i=1}^{r}\mfrakU_i$ such that every finite intersection of the \(\mfrakU_i\) is affine.
This is possible because \(\mfrakX\) is quasi-compact and separated.

Let \(\{\mcalM_i\}_{i \in I}\) be a filtered diagram in \(\mcalD_{\qcoh}(\mfrakX)\).
On an affine formal open \(\mfrakU=\Spf(R)\), colimits in the derived \(\mfrakm\)-complete category are computed by
\[
R\Gamma
\left(
\mfrakU,
\colim_{i \in I}^{\wedge}
\mcalM_i
\right)
\simeq
L\Lambda_\mfrakm
\left(
\colim_{i \in I}
R\Gamma(\mfrakU,\mcalM_i)
\right)
\]
in \(\mcalD(V)\).
For every \(M\in D(R)\), the complete--torsion equivalence gives $R\Gamma_{\mfrakm}L\Lambda_{\mfrakm}(M) \simeq R\Gamma_{\mfrakm}(M).$ Moreover, the local cohomology functor
commutes with colimits.
It follows that
\[
\begin{aligned}
R\Gamma_{\mfrakm}
R\Gamma
\left(
\mfrakU,
\colim_{i \in I}^{\wedge}
\mcalM_i
\right)
&\simeq
R\Gamma_{\mfrakm}
\left(
\colim_{i \in I}
R\Gamma(\mfrakU,\mcalM_i)
\right)\\
&\simeq
\colim_{i \in I}
R\Gamma_{\mfrakm}
R\Gamma(\mfrakU,\mcalM_i)
\end{aligned}
\]
in \(\mcalD(V)\).
The finite affine \v Cech complex associated with the chosen cover computes derived global sections.
Since filtered colimits commute with finite limits in a stable presentable \(\infty\)-category, the same conclusion holds on \(\mfrakX\).

Finally, completed tensor product with \(\omega_{\mfrakX}^{\bullet}\) preserves colimits, since it is a tensor functor in the presentable symmetric monoidal category \(\mcalD_{\qcoh}(\mfrakX)\).
This proves the first assertion.
The second follows because cohomology commutes with filtered colimits.
\end{proof}

\begin{lemma}\label{lem:matlis_equivalence}
    Let $\mfrakX$ be a proper formal scheme over $V$.  Let $D(-)=R\Hom_V(-,E)$ denote Matlis duality on $V$, where $E=E_V(V/\mfrakm)$, and $\Phi_{\mathfrak{X}}$ the functor from \Cref{lem:formal-supported-cohomology-filtered-colimits-2}.  Then for any $\mcalF\in \mathcal{D}_{\mathrm{qcoh}}(\mathfrak X)$ we have an equivalence
    \[R\Hom_{\mathfrak{X}}(\mcalF,\mcalO_{\mathfrak{X}})\simeq D\Phi_{\mathfrak{X}}(\mcalF).\]

    Furthermore, we have a natural isomorphism
    \[\Hom_{\mathcal{D}_{\mathrm{qcoh}}(\mfrakX)}(\mcalF,\mcalO_{\mfrakX})\simeq \Hom_V(H^0(\Phi_{\mfrakX}(\mcalF)), E)\]
\end{lemma}

\begin{proof}
First we prove the statement for compact objects $\mathcal{P}$, which by \Cref{lem:compact-objects-p-complete-formal} are perfect complexes.  Let $\omega_{\mathfrak{X}}^\bullet=f^\#\omega_V^\bullet$.  
Tensor--Hom adjunction and $\mcalO_{\mathfrak{X}}\simeq R\mathcal{H}om_{\mathfrak{X}}(\omega_{\mathfrak X}^\bullet,\omega_{\mathfrak{X}}^\bullet)$ give a natural isomorphism
\begin{equation*}
R\Hom_{\mfrakX}
\left(
\mcalP,\mcalO_{\mfrakX}
\right)
\simeq
R\Hom_{\mfrakX}
\left(
\mcalP,
R\sheafHom_{\mfrakX}
\left(
\omega_{\mfrakX}^{\bullet},
\omega_{\mfrakX}^{\bullet}
\right)
\right)
\simeq
R\Hom_{\mfrakX}
\left(
\mcalP
\widehat\otimes_{\mcalO_{\mfrakX}}^{\mathbf L}
\omega_{\mfrakX}^{\bullet},
\omega_{\mfrakX}^{\bullet}
\right).
\end{equation*}
For a perfect \(\mcalP\), the completed tensor product in the last term agrees with the ordinary derived tensor product, and the resulting complex belongs to \(D_{\coh}^{b}(\mfrakX)\).

Denote $\mfrakS=\mathrm{Spf}(V)$.  Formal Grothendieck duality \cite[Theorem~8.4]{alonso2005Duality}, together with \cite[Proposition~3]{alonsotarrio2002Correction}, yields a functorial isomorphism
\begin{equation}
    \label{SheafifiedFormalGrothendieckDualityForPerfectComplex}
Rf_*R\sheafHom_{\mfrakX}\left(\mcalP\otimes_{\mcalO_{\mfrakX}}^L\omega_{\mfrakX}^\bullet, \omega_{\mfrakX}^\bullet\right)\xrightarrow{\sim}R\sheafHom_{\mfrakS}\left(Rf_*(\mcalP\widehat{\otimes}_{\mcalO_{\mfrakX}}^L\omega_{\mfrakX}^\bullet),\omega_{V}^\bullet\right)
  \end{equation}
  in \(\mcalD(\mfrakS)\); in the present situation both sides belong to \( \mcalD_{\coh}^b(\mfrakS)\). Applying \(R\Gamma(\mfrakS, -)\) gives a functorial isomorphism
  \begin{equation}
    \label{FormalGrothendieckDualityForPerfectComplex}
    R\Hom_{\mfrakX}\left(\mcalP,\mcalO_{\mfrakX}\right)\simeq R\Hom_V\left(R\Gamma\left(\mfrakX,\mcalP\widehat{\otimes}_{\mcalO_{\mfrakX}}^L\omega_{\mfrakX}^\bullet\right),\omega_{V}^\bullet\right)
  \end{equation}
  in \(\mcalD(V)\).

Set
\[
K_{\mcalP}
\defeq 
R\Gamma
\left(
\mfrakX,
\mcalP
\widehat\otimes_{\mcalO_{\mfrakX}}^{\mathbf L}
\omega_{\mfrakX}^{\bullet}
\right)
\in D_{\coh}^{b}(V).
\]
Local duality over \(V\) gives
\[
R\Hom_V(K_{\mcalP},\omega_{V}^\bullet)
\simeq
R\Hom_V
\left(
R\Gamma_{\mfrakm}(K_{\mcalP}),E
\right);
\]
see \citeSta{0A84}.  We have now proved the claim for a perfect $\mathcal{P}$.  

Next assume that $\mcalF$ is general in $\mathcal{D}_{\mathrm{qcoh}}(\mathfrak{X})$.
By \Cref{lem:compact-objects-p-complete-formal}, we can write \(\mcalF\simeq\colim_{i\in I}^{\wedge}\mcalP_i\) as a filtered colimit of compact, hence perfect, objects in \(\mcalD_{\qcoh}(\mfrakX)\).

Therefore we have 
\[
\begin{aligned}
  R\Hom_{\mathfrak{X}}(\mcalF,\mcalO_{\mfrakX})&\simeq \lim_{i\in I^{\mathrm{op}}} R\Hom_{\mathfrak{X}}(\mathcal{P}_i,\mcalO_{\mfrakX})\\  
  &\simeq \lim_{i\in I^{\mathrm{op}}} D\Phi_{\mfrakX}(\mathcal{P}_i)\\
  &\simeq D(\colim_{i\in I}(\Phi_{\mfrakX}(\mcalP_i)))\\
  &\simeq D(\Phi_{\mfrakX}\mcalF)
\end{aligned}
\]
as required.  Here the second equivalence is by the perfect case of the statement, while the last is by \Cref{lem:formal-supported-cohomology-filtered-colimits-2}.  Taking $H^0$ gives the final claimed isomorphism by exactness of Matlis duality. 
\end{proof}

\begin{theorem}
\label{FormalIndSplitCriterion}
 Let $\mfrakX$ be a proper formal scheme over $V$.
Let $u\colon \mcalO_{\mfrakX}\to\mcalF$ be an arbitrary morphism in \(\mcalD_{\qcoh}(\mfrakX)\).
Then the following conditions are equivalent:
\begin{enumerate}
\item\label{itm:splitting_equivalence_split}
 \(u\) is split.
\item\label{itm:splitting_equivalence_ind_split} \(u\) is ind-split.
\item\label{itm:splitting_equivalence_cohomological}
The natural morphism
\begin{equation}\label{FormalDualizingCohomologyMapGeneral_new}
H^0_{\mfrakm}
\left(
\mfrakX,\omega_{\mfrakX}^{\bullet}
\right)
\to
H^0_{\mfrakm}
\left(
\mfrakX,
\mcalF
\widehat\otimes_{\mcalO_{\mfrakX}}^{\mathbf L}
\omega_{\mfrakX}^{\bullet}
\right)
\end{equation}
is injective.
\end{enumerate}
\end{theorem}

\begin{proof}
    The implication \((\ref{itm:splitting_equivalence_split})\Rightarrow (\ref{itm:splitting_equivalence_ind_split})\) follows by taking the constant diagram consisting of the single morphism \(u\).

    Now assume (\ref{itm:splitting_equivalence_ind_split}).  Write $u\simeq \colim_{i \in I}^{\wedge} u_i$ in $\left( \mcalD_{\qcoh}(\mfrakX) \right)_{\mcalO_{\mfrakX}/},$ where each $u_i\colon \mcalO_{\mfrakX}\to\mcalF_i$ is split.
By \Cref{lem:formal-supported-cohomology-filtered-colimits-2}, the map \eqref{FormalDualizingCohomologyMapGeneral_new} is the filtered colimit of the maps induced by the \(u_i\).
Each of these maps is split injective.
Therefore \eqref{FormalDualizingCohomologyMapGeneral_new} is injective.  

Finally assume (\ref{itm:splitting_equivalence_cohomological}).   
Then exactness of Matlis duality turns this into a surjection \(H^0(D(\Phi_{\mfrakX}(\mcalF)))\to H^0(D(\Phi_{\mfrakX}(\mcalO_{\mfrakX})))\).
By \Cref{lem:matlis_equivalence}, this is equivalent to
\begin{equation*}
    \Hom_{\mfrakX}(\mcalF,\mcalO_{\mfrakX})\twoheadrightarrow \Hom_{\mfrakX}(\mcalO_{\mfrakX},\mcalO_{\mfrakX})
\end{equation*}
and lifting the identity gives a retraction of \(u\). 
\end{proof}

\subsection{Lim-perfectoid splitting}

We restrict now to the case where \(V\) is a complete discrete valuation ring of mixed characteristic \((0,p)\), and let \(X\) be a projective \(V\)-scheme.
We write $\mfrakX\defeq \widehat X$ for its \(p\)-adic completion.

Let $\pi_{\mfrakX}\colon \mfrakX^{\pfd}\to\mfrakX$ be the perfectization of \(\mfrakX\) in the sense of \cite[Definition~4.1.4]{bhatt2025Aspects}, and put
\[
\mcalO_{\mfrakX,\pfd} \defeq  R(\pi_{\mfrakX})_* \mcalO_{\mfrakX^{\pfd}} \in \CAlg
\left(
\mcalD_{\qcoh}(\mfrakX)
\right).
\]
We write \(\eta_{\mfrakX}\colon\mcalO_{\mfrakX}\to\mcalO_{\mfrakX,\pfd}\) for the natural morphism.

\begin{definition}[\cite{bhatt2025Aspects} and \cite{IY26}]
\label{def:lim-perfectoid-split}
A \(V\)-scheme \(X\) with the \(p\)-adic formal completion \(\mfrakX\) is called  
\begin{enumerate}
\item \emph{lim-perfectoid split} if \(\eta_{\mfrakX}\) is split in \(\mcalD_{\qcoh}(\mfrakX)\).
\item \emph{globally lim-perfectoid pure}\footnote{In \cite{IY26}, this condition is also called lim-perfectoid split. However, we use pure to avoid confusion with the notion of splitting and ind-splitting and add the prefix globally to emphasize that this is a global condition.} if \(\eta_{\mfrakX}\) is ind-split in \(\mcalD_{\qcoh}(\mfrakX)\).
\end{enumerate}
We use the same terminology for bounded \(p\)-adic formal schemes.
\end{definition}

We note that by \Cref{FormalIndSplitCriterion}, these are equivalent if \(X\) is proper over \(V\).  
It also follows immediately that every perfectoid split scheme is lim-perfectoid split, where \emph{perfectoid split} means that there exists an affine morphism \(\pi \colon Y \to X\) such that the \(p\)-adic formal completion \(\mfrakY\) of \(Y\) is perfectoid and the natural morphism \(\mcalO_{\mfrakX} \to R\pi_*\mcalO_{\mfrakY}\) is split in \(\mcalD_{\qcoh}(\mfrakX)\) (\cite{IY26}).\footnote{Again, while \cite{IY26} uses the term perfectoid split for the ind-split version, we use the term perfectoid split to refer to the split version.}

\begin{proposition}
\label{prop:lim-perfectoid-split-permanence}
Let $f\colon\mfrakY\to\mfrakX$ be a quasi-compact and quasi-separated morphism of quasi-compact noetherian bounded \(p\)-adic formal schemes.
\begin{enumerate}
\item
Assume that \(\mfrakY\) is globally lim-perfectoid pure and that the canonical morphism
\begin{equation}\label{eq:cohomologically-split-morphism}
\mcalO_{\mfrakX}
\to
Rf_*\mcalO_{\mfrakY}
\end{equation}
admits a retraction in \(\mcalD_{\qcoh}(\mfrakX)\).
Then \(\mfrakX\) is globally lim-perfectoid pure.

\item
Let $j\colon\mfrakU\hookrightarrow\mfrakX$ be an open immersion.
If \(\mfrakX\) is globally lim-perfectoid pure, then so is \(\mfrakU\).
\end{enumerate}
\end{proposition}

\begin{proof}
We first prove (1).
Functoriality of perfectization gives a morphism $f^{\pfd}\colon \mfrakY^{\pfd}\to\mfrakX^{\pfd}$ and a commutative diagram
\begin{equation}\label{eq:perfectization-descent-square}
\begin{tikzcd}[column sep=large]
\mcalO_{\mfrakX}
\arrow[r,"\eta_{\mfrakX}"]
\arrow[d]
&
\mcalO_{\mfrakX,\pfd}
\arrow[d]
\\
Rf_*\mcalO_{\mfrakY}
\arrow[r,"Rf_*\eta_{\mfrakY}"']
&
Rf_*\mcalO_{\mfrakY,\pfd}.
\end{tikzcd}
\end{equation}
Here the right vertical morphism is obtained by pushing forward the canonical morphism $\mcalO_{\mfrakX^{\pfd}} \to R(f^{\pfd})_* \mcalO_{\mfrakY^{\pfd}}$ along \(\pi_{\mfrakX}\colon \mfrakX^{\pfd}\to\mfrakX\).

The functor $Rf_*\colon \mcalD_{\qcoh}(\mfrakY) \to \mcalD_{\qcoh}(\mfrakX)$ commutes with filtered colimits.
Indeed, both sides of the desired comparison are derived \(p\)-complete, and after derived reduction modulo \(p^m\) the assertion is the usual compatibility of quasi-compact and quasi-separated pushforward with filtered colimits.

Since \(\mfrakY\) is globally lim-perfectoid pure, $\eta_{\mfrakY}\colon \mcalO_{\mfrakY} \to \mcalO_{\mfrakY,\pfd}$ is a filtered colimit of split morphisms.
Applying \(Rf_*\), we conclude that $Rf_*\eta_{\mfrakY}\colon Rf_*\mcalO_{\mfrakY} \to Rf_*\mcalO_{\mfrakY,\pfd}$ is ind-split.

By assumption, $\mcalO_{\mfrakX} \to Rf_*\mcalO_{\mfrakY}$ is split.
Hence the composite
\[
\mcalO_{\mfrakX}
\to
Rf_*\mcalO_{\mfrakY}
\to
Rf_*\mcalO_{\mfrakY,\pfd}
\]
is ind-split: if $Rf_*\mcalO_{\mfrakY} \to\mcalF_i$ is a split approximation to \(Rf_*\eta_{\mfrakY}\), then the composite $\mcalO_{\mfrakX} \to Rf_*\mcalO_{\mfrakY} \to \mcalF_i$ is again split.

By the commutativity of \eqref{eq:perfectization-descent-square}, this composite factors through $\eta_{\mfrakX}\colon \mcalO_{\mfrakX} \to \mcalO_{\mfrakX,\pfd}.$ Therefore \Cref{lem:left-factor-of-ind-split} shows that \(\eta_{\mfrakX}\) is ind-split.
Thus \(\mfrakX\) is globally lim-perfectoid pure.

We next prove (2).
By the étale localization property of perfectization \cite[Section~4.2(5)]{bhatt2025Aspects}, there is a canonical equivalence $\mfrakU^{\pfd} \simeq \mfrakX^{\pfd}\times_{\mfrakX}\mfrakU.$ Consequently, $Lj^*\mcalO_{\mfrakX,\pfd} \simeq \mcalO_{\mfrakU,\pfd},$ and under this equivalence $Lj^*\eta_{\mfrakX} \simeq \eta_{\mfrakU}.$ Since \(Lj^*\) preserves filtered colimits and takes split morphisms to split morphisms, it takes ind-split morphisms to ind-split morphisms.
Hence the ind-splitting of \(\eta_{\mfrakX}\) implies that of \(\eta_{\mfrakU}\).
\end{proof}

We now apply the preceding proposition to projective spectra.

\begin{proposition}
\label{prop:lim-perfectoid-pure-proj-lim-split}
Let \(V\) be a complete discrete valuation ring of mixed characteristic \((0,p)\), and let $R=\bigoplus_{n\geq0}R_n$ be a finitely generated positively graded \(V\)-algebra such that $R_0=V.$ Assume that the \(p\)-adic completion \(\widehat{R}\) is lim-perfectoid pure.
Then $X\defeq \Proj(R)$ is lim-perfectoid split.
\end{proposition}
\begin{proof}
Put $U \defeq \Spec(R)\setminus V(R_+)$, and let $q\colon U\to X$ be the natural morphism.
Since $\widehat{R}$ is lim-perfectoid pure, $\Spf(\widehat{R})$ is globally lim-perfectoid pure.
Hence its open formal subscheme $\widehat U$ is globally lim-perfectoid pure by \Cref{prop:lim-perfectoid-split-permanence}(2).

The morphism $q$ is affine, and there is a natural graded decomposition
\[
q_*\mcalO_U\simeq\bigoplus_{n\in\setZ}\mcalO_X(n),
\]
whose degree zero summand is $\mcalO_X$.  This comes with a retraction onto this degree zero summand, hence so does its completion.
Applying \Cref{prop:lim-perfectoid-split-permanence}(1) to $\widehat q$, we conclude that $X$ is globally lim-perfectoid pure, and hence lim-perfectoid split by \Cref{FormalIndSplitCriterion}.
\end{proof}

\subsection{Complete intersection models}

%\begin{lemma}\label{lem:ci-cone-splitting}
%Let $k$ be a perfect field of characteristic $p>0$, and let $R$ be a flat finitely generated $\Z_{\geq 0}$-graded $W(k)$-algebra with $R_0=W(k)$.
%Assume that $R$ is a complete intersection and that $R$ is quasi-$F$-split, or that $R/pR$ is quasi-$F$-split.
%Then the $p$-adic completion $\widehat{R}$ is perfectoid pure, and $\Proj(R)$ is lim-perfectoid split.
%\end{lemma}

%\begin{proof}
%Quasi-$F$-splitting of $R$ passes to $\widehat{R}$ and to its localizations.
%By \cite[Theorem~5.7]{Yoshikawa25v7} and \cite[Lemma~4.10]{bhatt2024Perfectoid}, $\widehat{R}$ is perfectoid pure. 
%By \Cref{prop:lim-perfectoid-pure-proj-lim-split}, $\Proj(R)$ is lim-perfectoid split.
%\end{proof}

% \todo{Joe: I commented out a lemma above and moved its very short proof into the places where it was cited because it made them easier to read.}

\begin{lemma}\label{lem:lift-section-CI}
Let $k$ be an algebraically closed field of characteristic $p>0$.
Let $X$ be a flat projective $W(k)$-scheme and let $L$ be a line bundle on $X$, with $\var L\defeq L|_{X_k}$.
Suppose that $H^1(X_k,\var L^{\otimes n})=0$ for every $n\geq0$ and that the full section ring has a homogeneous presentation
\[
\var{R}\defeq \bigoplus_{n\geq0}H^0(X_k,\var L^{\otimes n})
 \simeq k[x_0,\ldots,x_N]/(\var f_1,\ldots,\var f_c),
\]
where the variables have positive degrees and $\var f_1,\ldots,\var f_c$ form a regular sequence.
Then $R\defeq \bigoplus_{n\geq0}H^0(X,L^{\otimes n})$ has a presentation $R\simeq W(k)[x_0,\ldots,x_N]/(f_1,\ldots,f_c),$ where each \(f_1, \dots, f_c\) is a homogeneous regular sequence and reduces to $\var f_1, \dots, \var f_c$.
Moreover, $R/pR\simeq\var{R}$.
If $\var L$ is ample, then $L$ is relatively ample and $X\simeq\Proj R$.
\end{lemma}

\begin{proof}
For every $n\geq0$, the cohomology sequence associated with
multiplication by $p$ on $L^{\otimes n}$ and the vanishing
$H^1(X_k,\var L^{\otimes n})=0$ show that multiplication by $p$
on $H^1(X,L^{\otimes n})$ is surjective.
Since this is a finite $W(k)$-module, Nakayama's lemma gives
\[
H^1(X,L^{\otimes n})=0,
\qquad
R_n/pR_n\simeq\var{R}_n.
\]
Moreover, each $R_n$ is finite and $p$-torsion free over $W(k)$,
hence free.

Lifting the homogeneous generators of $\var{R}$ gives a graded
homomorphism
\[
P\defeq W(k)[x_0,\ldots,x_N]\to R,
\]
which is surjective by Nakayama's lemma applied degreewise.
Let $I$ be its kernel.
Since $R$ is $W(k)$-flat, tensoring
\[
0\to I\to P\to R
\to0
\]
with $k$ identifies $I/pI$ with
$(\var f_1,\ldots,\var f_c)\subseteq P/pP$.
Choose homogeneous lifts $f_j\in I$ and put
$J=(f_1,\ldots,f_c)$.
Then $I=J+pI$, so $I/J=p(I/J)$.
Each graded piece of $I/J$ is a finite $W(k)$-module.
Applying Nakayama's lemma degreewise therefore gives $I=J$.

We prove by induction on $j$ that $f_1,\ldots,f_j,p$ is a
regular sequence in $P$.
The case $j=0$ is clear.
Suppose that the assertion holds for some $0\leq j<c$, and set
\[
P_j\defeq P/(f_1,\ldots,f_j),
\qquad
\var P_j\defeq P_j/pP_j
 \simeq k[x_0,\ldots,x_N]/(\var f_1,\ldots,\var f_j).
\]
The rows in the following commutative diagram are exact:
\[
\begin{tikzcd}
0 \arrow[r]
& P_j \arrow[r,"\cdot p"] \arrow[d,"\cdot f_{j+1}"]
& P_j \arrow[r] \arrow[d,"\cdot f_{j+1}"]
& \var P_j \arrow[r] \arrow[d,"\cdot\var f_{j+1}"]
& 0 \\
0 \arrow[r]
& P_j \arrow[r,"\cdot p"]
& P_j \arrow[r]
& \var P_j \arrow[r]
& 0.
\end{tikzcd}
\]
Since $\var f_1,\ldots,\var f_c$ is a regular sequence,
the rightmost nonzero vertical map is injective.
Put
\[
K_j\defeq \operatorname{Ker}
\bigl(P_j\xrightarrow{\cdot f_{j+1}}P_j\bigr).
\]
The snake lemma shows that $K_j=pK_j$ and that multiplication
by $p$ on $P_{j+1}=P_j/f_{j+1}P_j$ is injective.
Since $f_{j+1}$ is homogeneous, $K_j$ is graded, and each of its
graded pieces is a finite $W(k)$-module.
Nakayama's lemma therefore gives $K_j=0$.
Thus $f_{j+1}$ is a nonzerodivisor on $P_j$, and $p$ is a
nonzerodivisor on $P_{j+1}$.
This proves the induction step.
In particular, $f_1,\ldots,f_c$ is a regular sequence.

Finally, if $\var L$ is ample, then
\citeSta{0D2S} shows that $L$ is relatively
ample over an open neighborhood of the closed point of
$\Spec W(k)$.
Since $W(k)$ is local, this neighborhood is all of
$\Spec W(k)$.
Consequently, $L$ is relatively ample and the canonical
morphism $X\to\Proj R$ is an isomorphism.
\end{proof}

\section{Birational permanence of lim-perfectoid splitting}
\label{sec:crepant-resolutions}

The aim of this section is to prove \Cref{birational-descent} (\Cref{intro:birational-descent}), which says that lim-perfectoid splitting is invariant under certain crepant birational morphisms.
%Throughout the following sections, a lift over $W(k)$ means a flat projective $W(k)$-scheme with the specified special fiber.
All perfectizations are formed after $p$-adic completion.

\begin{lemma}\label{lem:genus-zero-etale}
Let $C$ be a proper, connected, reduced curve over an algebraically closed field $L$ of characteristic zero.
If $H^1(C,\mcalO_C)=0$, then $H^1_{\mathrm{\acute et}}(C,\setF_p)=0$ for every prime $p$.
% The same assertion holds for the analytification when $L$ is complete nonarchimedean.
\end{lemma}

\begin{proof}
Since $C$ is proper, connected, and reduced, we have $H^0(C,\mcalO_C)=L$.
Since \(H^1(C,\mcalO_C)=0\), every irreducible component of the normalization of \(C\) has genus zero.
Hence \(\operatorname{Pic}(C)[p]=0\) by \citeSta{0C20}.
Hence the isomorphisms
\begin{equation*}
    \operatorname{Pic}(C)[p]\cong H^1_{\mathrm{\acute et}}(C,\mu_p)\cong H^1_{\mathrm{\acute et}}(C,\mathbb{F}_p)
\end{equation*}
given by \cite[Exp. XI, Cor. 6.3 and 6.6]{SGA1} prove the assertion.
\qedhere
% \sout{We first show that $\operatorname{Pic}(C)[p]=0$.
% Let $\mcalM$ be a line bundle with a chosen isomorphism $\mcalM^{\otimes p}\simeq\mcalO_C$.
% Then $\deg\mcalM=0$, and hence
% \[
% \chi(C,\mcalM)=\deg\mcalM+\chi(C,\mcalO_C)=1.
% \]
% Thus there exists a nonzero section $s\in H^0(C,\mcalM)$.
% Under the chosen isomorphism, $s^{\otimes p}$ is a global function on $C$.
% Since $C$ is reduced and $s\neq0$, this function is a nonzero element of $L$.
% Consequently, $s$ is nowhere vanishing and trivializes $\mcalM$.}

% \sout{The Kummer sequence on the \'etale site of $C$ gives an exact sequence
% \[
% 0\to L^\times/(L^\times)^p
% \to H^1_{\mathrm{\acute et}}(C,\mu_p)
% \to\operatorname{Pic}(C)[p]
% \to0.
% \]
% The outer terms vanish because $L$ is algebraically closed and $\operatorname{Pic}(C)[p]=0$.
% Choosing a primitive $p$th root of unity in $L$ identifies $\mu_p$ with the constant sheaf $\setF_p$, so $H^1_{\mathrm{\acute et}}(C,\setF_p)=0$.}

% For the analytic assertion, proper rigid GAGA identifies finite \'etale covers of $C$ with finite \'etale covers of $C^{\mathrm{an}}$, and hence identifies their $\setF_p$-torsors; see \cite{ConradNonarchimedean}*{Example~3.2.9}.
% It follows that $H^1_{\mathrm{\acute et}}(C^{\mathrm{an}},\setF_p)=0$ as well.
\end{proof}

\begin{theorem} \label{thm:exceptional-fiber-connectivity}
    Let $k$ be a perfect field of characteristic $p>0$, and put $V\defeq W(k)$.
    Let $Z$ be a finite $V$-scheme and let $q\colon E\to Z$ be a proper surjective morphism.
    Suppose that, for every geometric point $z\to Z$, the reduced geometric fiber $E_{z,\mathrm{red}}$ is either a point or a connected proper curve with $H^1(E_{z,\mathrm{red}},\mcalO)=0$.
    Then
    \begin{equation*}
        R\Gamma_{(p)}\fib\left(R\Gamma(Z^{\pfd},\mcalO)\to R\Gamma(E^{\pfd},\mcalO)\right)\in D^{\geq4}(V).
    \end{equation*}
\end{theorem}

\begin{proof}
    Write $\mfrakS \defeq \Spf(V)$ and let $g\colon\widehat Z\to\mfrakS$ and $h\colon\widehat E\to\mfrakS$ be the structure morphisms.
    Set
    \begin{align*}
        \mcalD & \defeq\fib\left(Rg^{\pfd}_*\mcalO_{Z^{\pfd}}\to Rh^{\pfd}_*\mcalO_{E^{\pfd}}\right)\in\mcalD_{\qcoh}(\mfrakS^{\pfd}), \\
        \Delta_V & \defeq R\Gamma(\mfrakS^{\pfd},\mcalD) \cong \fib(R\Gamma(Z^{\pfd}, \mcalO) \to R\Gamma(E^{\pfd}, \mcalO)) \in\mcalD(V).
    \end{align*}
    All quotients of complexes by $p^n$ below are derived quotients.
    Let $C$ be the completed algebraic closure of $\operatorname{Frac}(V)$ and let $\kappa\defeq\mcalO_C/\sqrt{p\mcalO_C}$.
    By \cite{bhatt2025Aspects}*{Example~4.5.2}, $\rho\colon\Spf(\mcalO_C)\to\mfrakS^{\pfd}$ is an fpqc torsor under a flat affine group scheme.
    Since $g$ and $h$ are morphisms of finite type, the right adjoints $(g^{\pfd})_*$ and $(h^{\pfd})_*$ commute with any base change by \cite{bhatt2025Aspects}*{Corollary~4.6.4}.
    Thus base change along $\rho$ identifies $L\rho^*\mcalD$ with
    \begin{equation*}
        \Delta_{\mcalO_C}\defeq\fib\left(R\Gamma((Z_{\mcalO_C})^{\pfd},\mcalO)\to R\Gamma((E_{\mcalO_C})^{\pfd},\mcalO)\right) \in \widehat{\mcalD}(\mcalO_C).
    \end{equation*}
    We will show that \(R\Gamma_{(p)}(\Delta_V) \in \mcalD^{\geq 4}(V)\) by the following 5 steps.

\medskip
    \noindent\textbf{Step~1:} $(\Delta_{\mcalO_C}/p)^a\in \mcalD^{\geq3}(\mcalO_C)^a$.

    % Put $Z_\eta\defeq(\widehat{Z_{\mcalO_C}})_\eta$ and $E_\eta\defeq(\widehat{E_{\mcalO_C}})_\eta$.
    % Since $Z$ and $E$ are proper over $V$, these adic generic fibers identify with $(Z_C)^{\mathrm{an}}$ and $(E_C)^{\mathrm{an}}$, respectively.
   
Almost mathematics below is taken with respect to $\sqrt{p\mcalO_C}$.
Since $Z_C$ is a finite $C$-scheme, it has finitely many $C$-valued points denoted by $z_1,\ldots,z_r$. 
Then we have
\begin{equation*}   Z_{C,{\mathrm{red}}}\simeq\coprod_{i=1}^r\Spec(C), \qquad E_{C,{\mathrm{red}}}\simeq \coprod_{i=1}^rE_{z_i,\mathrm{red}}.
\end{equation*}
By hypothesis, each $E_{z_i,\mathrm{red}}$ is nonempty and connected.
Since the \'{e}tale site is insensitive to nilpotents, and sections of the constant sheaf $\setF_p$ are constant on connected components, the pullback induced by $q_C \colon E_C \to Z_C$ identifies with the coordinatewise identity under
    \begin{equation*}
        H^0_{\mathrm{\acute et}}(Z_C,\setF_p)\simeq\setF_p^r,\qquad H^0_{\mathrm{\acute et}}(E_C,\setF_p)\simeq\prod_{i=1}^rH^0_{\mathrm{\acute et}}(E_{z_i,\mathrm{red}},\setF_p)\simeq\setF_p^r.
    \end{equation*}
    Moreover,  \Cref{lem:genus-zero-etale} gives $H^1_{\mathrm{\acute et}}(E_C,\setF_p)=0$, and  $H^i_{\acute et}(Z_C,\mathbb{F}_p)=0$ for $i>0$ since $Z_C$ is a finite $C$-scheme.
    Hence the unit map
    $\setF_{p,Z_C}\to Rq_{C,*}\setF_{p,E_C}$
    induces an isomorphism on $H^0_{\mathrm{\acute et}}$, and $H^1_{\mathrm{\acute et}}$.  Using this, 
    the associated long exact sequence gives
    \begin{equation*}
        K_{\mathrm{\acute et}}\defeq\fib\left(R\Gamma_{\mathrm{\acute et}}(Z_C,\setF_p)\to R\Gamma_{\mathrm{\acute et}}(E_C,\setF_p)\right)\in D^{\geq3}(\setF_p).
    \end{equation*}
% By \cite[Theorem 8.1.1]{bhatt2025Aspects}, we have $(\Delta_{\mcalO_C}/p)^a\in D^{\geq3}(\mcalO_C)^a$, as desired {\blue Commutativity of proper pushforward and the description of RH for perfectoid rings by \(\Psi\).}.

    Put \(T=\Spec(\mcalO_C)\). For \(X=Z_{\mcalO_C},E_{\mcalO_C}\), let \(f\colon X\to T\) denote the structure morphism, which is proper. Let \(\widehat f\colon\mfrakX\to\mfrakT\) denote its \(p\)-adic completion, and let \(f_C\colon X_C\to\Spec(C)\) denote its generic fiber.
    Applying the Riemann--Hilbert functor \(\RH_{\prism}^{alg}\) for schemes in \cite{bhatt2025Aspects}*{Theorem 8.1.1}, we have isomorphisms
    \begin{equation*}
        (R\Gamma(\mfrakX^{\pfd}, \mcalO)/p)^a \cong (R\widehat{f}^{\pfd}_*(\mcalO_{\mfrakX^{\pfd}}/p))^a \cong (R\widehat{f}^{\pfd}_*(\RH_{\prism}^{alg}(\setF_{p, X_C}))) \cong \RH_{\prism}^{alg}(R(f_C)_*(\setF_{p, X_C}))
    \end{equation*}
    in \(\mcalD_{\qcoh}(\mcalO_C/p)^a\).
    
   % \sout{Let \(\nu\colon\Spa(C,\mcalO_C)_{\et}\to\Spec(C)_{\et}\) be the natural morphism of topoi.
   % Since \(C\) is algebraically closed, both étale topoi are equivalent to the topos of a point.
   % Under the resulting identifications of their derived categories with \(\mcalD(\setF_p)\), the functor \(\nu^*\) is the identity, and \(R(f_C)_*\setF_{p,X_C}\) corresponds to \(R\Gamma_{\et}(X_C,\setF_p)\).
   % Thus, \(\nu^*R(f_C)_*\setF_{p,X_C}\) is the constant complex associated with \(R\Gamma_{\et}(X_C,\setF_p)\).}

       Let \(\nu\colon\Spa(C,\mcalO_C)_{\et}\to\Spec(C)_{\et}\) be the natural morphism of topoi.
    Since \(C\) is algebraically closed, \(\nu^*R(f_C)_*\setF_{p,X_C}\) is the constant complex associated with \(R\Gamma_{\et}(X_C,\setF_p)\).
    As \(\mcalO_C\) is perfectoid, the normalization in \cite{bhatt2025Aspects}*{Theorem~8.1.1} and the computation on a geometric point in \cite{bhatt2025Aspects}*{Example~1.1.10}, with \(\setF_p\)-coefficients, give
    \begin{equation*}
        \RH_{\prism}^{alg}(R(f_C)_*\setF_{p,X_C})\cong\RH_{\prism}^a(\nu^*R(f_C)_*\setF_{p,X_C})\cong\left(R\Gamma_{\et}(X_C,\setF_p)\otimes^L_{\setF_p}\mcalO_C/p\right)^a
    \end{equation*}
    in \(\mcalD(\mcalO_C/p)^a\).
    These identifications are natural in \(X\); taking the fiber of the morphism induced by \(q_{\mcalO_C} \colon E_{\mcalO_C} \to Z_{\mcalO_C}\) therefore gives
    \begin{equation*}
        (\Delta_{\mcalO_C}/p)^a\cong\left(K_{\et}\otimes^L_{\setF_p}\mcalO_C/p\right)^a.
    \end{equation*}
    Since tensoring over $\mathbb{F}_p$ and almostifying are exact,  \(K_{\et}\in\mcalD^{\geq3}(\setF_p)\) implies \((\Delta_{\mcalO_C}/p)^a\in\mcalD^{\geq3}(\mcalO_C)^a\).

\medskip
    \noindent\textbf{Step~2:} $\Delta_{\mcalO_C}\otimes_{\mcalO_C}^{\mathbf L}\kappa=0$.

    The field $\kappa$ is algebraically closed, so the scheme $(Z_\kappa)_{\mathrm{red}}$ is a finite disjoint union of copies of $\Spec(\kappa)$.
    Write these points as $w_1,\ldots,w_s$.
    As above, the nilpotent thickening of each $w_i$ in $Z_\kappa$ pulls back to a nilpotent thickening of $E_{w_i}$ in $E_\kappa$.
    Since perfection is insensitive to nilpotents, this gives
    \begin{equation*}
        (E_\kappa)^{\perf}\simeq\coprod_{i=1}^s(E_{w_i,\mathrm{red}})^{\perf}.
    \end{equation*}
    Properness, reducedness, and connectedness give $H^0(E_{w_i,\mathrm{red}},\mcalO)=\kappa$.
    The hypothesis gives the vanishing of $H^1$, and the dimension bound gives $H^j(E_{w_i,\mathrm{red}},\mcalO)=0$ for $j>1$.
    For any qcqs scheme $Y$ of characteristic $p$, cohomology of its perfection is computed by the filtered colimit under Frobenius:
    \begin{equation*}
        R\Gamma(Y^{\perf},\mcalO)\simeq\operatorname*{colim}_{F}R\Gamma(Y,\mcalO).
    \end{equation*}
    Since $\kappa$ is perfect, the unit map $\kappa=H^0(w_i,\sO)\to R\Gamma((E_{w_i,\mathrm{red}})^{\perf},\mcalO)$ is therefore an isomorphism for every $i$.
    Thus the natural map
    \begin{equation}
        \label{eq:perfect-fiber-isomorphism}
        R\Gamma((Z_\kappa)^{\perf},\mcalO)\xrightarrow{\sim}R\Gamma((E_\kappa)^{\perf},\mcalO)
    \end{equation}
    identifies with the isomorphism $\kappa^{{\oplus} s}\to\kappa^{{\oplus s}}$ induced componentwise by the unit maps.

    To apply base change, let $i\colon\Spec(\kappa)\to\Spf(\mcalO_C)$ be the inclusion, and let $f_{X,\kappa}\colon X_\kappa\to\Spec(\kappa)$ be the structure morphism for $X=Z,E$.
    Perfectization preserves fiber products by \cite{bhatt2025Aspects}*{\S~4.2(1)}, is the identity on perfectoid formal schemes, and agrees with perfection in characteristic $p$.
    Hence the special-fiber square induces a cartesian square
    \begin{equation*}
        \begin{tikzcd}
            (X_\kappa)^{\perf} \arrow[r,"j_X"] \arrow[d,"f_{X,\kappa}^{\perf}"'] & (X_{\mcalO_C})^{\pfd} \arrow[d,"f_X^{\pfd}"] \\
            \Spec(\kappa) \arrow[r,"i"'] & \Spf(\mcalO_C).
        \end{tikzcd}
    \end{equation*}
    Both $\mcalO_C$ and $\kappa$ are perfectoid rings.
    Applying \cite{bhatt2025Aspects}*{Corollary~4.6.4} to the finite type morphism $f_X\colon\widehat{X_{\mcalO_C}}\to\Spf(\mcalO_C)$ and the base change $i$ shows that the canonical morphism
    \begin{equation*}
        Li^*R(f_X^{\pfd})_*\mcalO_{(X_{\mcalO_C})^{\pfd}}\to R(f_{X,\kappa}^{\perf})_*Lj_X^*\mcalO_{(X_{\mcalO_C})^{\pfd}}\simeq R(f_{X,\kappa}^{\perf})_*\mcalO_{(X_\kappa)^{\perf}}
    \end{equation*}
    is an isomorphism in $\mcalD(\kappa)$.
    Under the identifications of quasi-coherent complexes on the two affine bases, this is precisely
    \begin{equation*}
        R\Gamma((X_{\mcalO_C})^{\pfd},\mcalO)\otimes_{\mcalO_C}^{\mathbf L}\kappa\xrightarrow{\sim}R\Gamma((X_\kappa)^{\perf},\mcalO).
    \end{equation*}
    By naturality in $X$, taking the fiber of morphisms induced from \(q \colon E \to Z\) gives
    \begin{equation*}
        \Delta_{\mcalO_C}\otimes_{\mcalO_C}^{\mathbf L}\kappa\simeq\fib\left(R\Gamma((Z_\kappa)^{\perf},\mcalO)\to R\Gamma((E_\kappa)^{\perf},\mcalO)\right),
    \end{equation*}
    which is zero by the isomorphism \eqref{eq:perfect-fiber-isomorphism} above, and hence $(\Delta_{\mcalO_C}/p)\otimes_{\mcalO_C}^{\mathbf L}\kappa=0$.

  \medskip
    \noindent\textbf{Step~3:} $\Delta_{\mcalO_C}/p\in D^{\geq3}(\mcalO_C)$.

    The fiber sequence
    \begin{equation*}
        \left((\Delta_{\mcalO_C}/p)^a\right)_!\to\Delta_{\mcalO_C}/p\to (\Delta_{\mcalO_C}/p)\otimes^L_{\mcalO_C}\kappa
    \end{equation*}
    given by \cite{bhatt2025Aspects}*{Construction~3.3.2} gives $\Delta_{\mcalO_C}/p\simeq((\Delta_{\mcalO_C}/p)^a)_!$ since the rightmost term vanishes by Step~2.
    The functor $(-)_!$ is computed by tensoring with $\sqrt{p\mcalO_C}$, which is flat because $\mcalO_C$ is a valuation ring.
    It therefore preserves the lower cohomological bound {from Step 1}, and so $\Delta_{\mcalO_C}/p\in D^{\geq3}(\mcalO_C)$.

 \medskip
    \noindent\textbf{Step~4:} $\Delta_V/p^n\in D^{\geq3}(V)$ for every $n\geq1$.

    Let $U_\bullet$ be the \v{C}ech nerve of $\rho$, and write
    \begin{equation*}
        U_n\defeq\underbrace{\Spf(\mcalO_C)\times_{\mfrakS^{\pfd}}\cdots\times_{\mfrakS^{\pfd}}\Spf(\mcalO_C)}_{n+1\text{ factors}}.
    \end{equation*}
    By \cite{bhatt2025Aspects}*{\S~4.2(9)}, each $U_n$ is isomorphic to an affine perfectoid formal scheme \(\Spf(A_n)\), and compatibility with fiber products gives
    \begin{equation*}
        A_n\simeq\left(\underbrace{\mcalO_C\widehat\otimes_V\cdots\widehat\otimes_V\mcalO_C}_{n+1\text{ factors}}\right)_{\perfd},\qquad A_0=\mcalO_C.
    \end{equation*}
    Since $\rho$ is an fpqc torsor, each vertex projection $U_n\to U_0$ is $p$-completely flat; in particular, $A_n/p$ is flat over $\mcalO_C/p$.
    Writing $\rho_n\colon U_n\to\mfrakS^{\pfd}$ for the structure map, since we know \(L\rho^*\mcalD \cong \Delta_{\mcalO_C}\), we have
    \begin{equation*}
        R\Gamma(U_n,L\rho_n^*(\mcalD/p))\simeq(\Delta_{\mcalO_C}/p)\otimes_{\mcalO_C/p}^{\mathbf L}(A_n/p)\in D^{\geq3}(V)
    \end{equation*}
    by Step~3 and the flatness of $A_n/p$ over $\mcalO_C/p$.
    Fpqc descent therefore identifies
    \begin{align*}
        \Delta_V/p&\simeq R\Gamma(\mfrakS^{\pfd},\mcalD/p)\\ &\simeq\operatorname{Tot}_{[n]\in\Delta}R\Gamma(U_n,L\rho_n^*(\mcalD/p))\\ &\simeq\operatorname{Tot}_{[n]\in\Delta}\left((\Delta_{\mcalO_C}/p)\otimes_{\mcalO_C/p}^{\mathbf L}(A_n/p)\right)\in D^{\geq3}(V).
    \end{align*}
    Here the first isomorphism uses the exactness of $R\Gamma$, and the lower bound follows from the closure of $D^{\geq3}(V)$ under limits.

    Finally, the fiber sequences
    \begin{equation*}
        \Delta_V/p^{n-1}\xrightarrow{\cdot p}\Delta_V/p^n\to\Delta_V/p\qquad(n\geq2)
    \end{equation*}
    show by induction that $\Delta_V/p^n\in D^{\geq3}(V)$ for every $n\geq1$.

\medskip
    \noindent\textbf{Step~5:} $R\Gamma_{(p)}(\Delta_V)\in D^{\geq4}(V)$.

    The transition morphisms $\Delta_V/p^n\to\Delta_V/p^{n+1}$ induced on cofibers by
    \begin{equation*}
        \begin{tikzcd}
            \Delta_V \arrow[r,"p^n"] \arrow[d,"\mathrm{id}"'] & \Delta_V \arrow[d,"p"] \\
            \Delta_V \arrow[r,"p^{n+1}"'] & \Delta_V
        \end{tikzcd}
    \end{equation*}
    give
    \begin{equation*}
        R\Gamma_{(p)}(\Delta_V)\simeq\fib\left(\Delta_V\to\Delta_V[1/p]\right)\simeq\left(\colim_{n\geq1}\Delta_V/p^n\right)[-1]\in D^{\geq4}(V),
    \end{equation*}
    as desired.
\end{proof}

\begin{lemma}\label{lem:rational-contraction-fibers}
Let $u\colon S\to T$ be a proper birational morphism of normal projective surfaces over an algebraically closed field, and suppose that $Ru_*\mcalO_S\simeq\mcalO_T$.
Then for every $t\in T$, if we set $F=(S_t)_{\red}$ then $F$ is connected and we have $H^1(F,\mcalO_{F})=0$.  
% \sout{every reduction of nonempty fiber is a point or a connected proper curve $F$ with $H^1(F,\mcalO_F)=0$.}
\end{lemma}

\begin{proof}
Connectedness follows from $u_*\mcalO_S=\mcalO_T$ and Stein factorization.
It follows from \cite[0E7F]{stacks-project} that $H^1(S_t,\mcalO_{S_t})=0$.  
Then we have a surjection $H^1(S_t,\mcalO_{S_t})\twoheadrightarrow H^1(F,\mcalO_F)$. Indeed, the kernel of \(\mathcal O_{S_t}\to\mathcal O_F\) is supported in dimension at most one, so its second cohomology vanishes.
\qedhere

% \sout{Connectedness follows from $u_*\mcalO_S=\mcalO_T$ and Stein factorization.
% Fix such a closed point $t$, let $F_n=S\times_T\Spec (\mcalO_{T,t}/\mfrakm_t^n)$, and put $F=(u^{-1}(t))_{\mathrm{red}}$.
% By} \citeSta{02OC}\sout{, formal functions identifies $\varprojlim_n H^1(F_n,\mcalO_{F_n})$ with the completed stalk of $R^1u_*\mcalO_S$, which is zero.
% The transition maps in this inverse system are surjective: their kernels are coherent sheaves supported on a scheme of dimension at most one, whose second cohomology vanishes.
% Hence $H^1(F_n,\mcalO_{F_n})=0$ for every $n$.
% The quotient $\mcalO_{F_1}\to\mcalO_F$ has a kernel with the dimension at most 
% one, so $H^1(F_1,\mcalO_{F_1})\to H^1(F,\mcalO_F)$ is surjective and the latter group vanishes.}
\end{proof}

\begin{theorem}[{\Cref{intro:birational-descent}}]
\label{birational-descent}
Let $k$ be a perfect field of characteristic $p>0$.
Let $\pi\colon X\to Y$ be a proper crepant birational morphism between integral flat projective $W(k)$-schemes.
Suppose that the closed fibers $Y_k$ and $X_k$ are normal Gorenstein surfaces and that the natural morphism $\mcalO_Y\to R\pi_*\mcalO_X$ is an isomorphism.
Then $Y$ is lim-perfectoid split if and only if $X$ is lim-perfectoid split.
\end{theorem}

\begin{proof}
{
Put $S=\Spec {W(k)}$, and let $\eta$ be its generic point.
Since $Y_k$ and $X_k$ are normal Gorenstein, so are $Y$ and $X$.
Since $X$ and $Y$ are flat over $S$, Tor-independent base change \citeSta{08IB} gives
\[
R(\pi_s)_*\mcalO_{X_s}\simeq\mcalO_{Y_s}
\qquad(s\in S),
\]
where $\pi_s\colon X_s\to Y_s$ is the induced morphism.
Then $\pi$ is an isomorphism over the generic point of $Y_k$ since $Y$ is normal, and hence $\pi_k$ is birational.

Let $Z\subset Y$ be the reduced complement of the largest open subset over which $\pi$ is an isomorphism.
Since $\pi_k$ and $\pi_\eta$ are birational morphisms of normal surfaces, $Z\to S$ has finite fibers. 
Being proper and quasi-finite over $S$, it is finite.

Put $E=X\times_Y Z$, and let $q\colon E\to Z$ and
$i\colon Z\hookrightarrow Y$ be the natural morphisms.
Applying \Cref{lem:rational-contraction-fibers} to the
geometric base changes of $\pi_k$ and $\pi_\eta$,
componentwise if necessary, we see that, for every
geometric point $\var z\to Z$, the reduction
$E_{\var z,\mathrm{red}}$ is a connected proper curve with
$H^1(E_{\var z,\mathrm{red}},
\mcalO_{E_{\var z,\mathrm{red}}})=0$.

We now pass to $p$-adic completions, retaining the same notation.
By the hypothesis, the projection formula, and the
crepantness of $\pi$, we have
\[
\omega_Y
\simeq R\pi_*\mcalO_X\otimes\omega_Y
\simeq R\pi_*\omega_X.
\]
The h-descent theorem
\cite{bhatt2025Aspects}*{Theorem~4.8.1}
gives a fiber sequence
\[
Ri_*\fib\left(
\mcalO_{Z,\pfd}\to Rq_*\mcalO_{E,\pfd}
\right)
\to\mcalO_{Y,\pfd}
\to R\pi_*\mcalO_{X,\pfd}.
\]
Since $Z$ is finite over the local ring $W(k)$,
its coordinate ring is semilocal, so $i^*\omega_Y$ is trivial.
After tensoring this fiber sequence with $\omega_Y$ and taking $H^3_{(p)}(-)$, \Cref{thm:exceptional-fiber-connectivity} shows that the lower horizontal map in the following commutative
diagram is injective:
\[
\begin{tikzcd}
H^3_{(p)}(Y,\omega_Y)
  \arrow[r,"\simeq"] \arrow[d]
&
H^3_{(p)}(X,\omega_X) \arrow[d]
\\
H^3_{(p)}(Y,\mcalO_{Y,\pfd}\otimes\omega_Y)
  \arrow[r,hookrightarrow]
&
H^3_{(p)}(X,\mcalO_{X,\pfd}\otimes\omega_X).
\end{tikzcd}
\]
The assertion now follows from
\Cref{FormalIndSplitCriterion}.
}
% Applying \Cref{lem:rational-contraction-fibers} to the corresponding geometric-fiber morphism of $\pi$, componentwise if necessary, shows that this reduction is a point or a connected proper curve $F$ with $H^1(F,\mcalO_F)=0$.
% All the hypotheses of \Cref{pre-birational-descent} are therefore satisfied, and the desired equivalence follows.
\end{proof}

\begin{corollary}\label{composition-birational}
Let $k$ be an algebraically closed field of characteristic $p>0$ and put $V=W(k)$.
Let $\var{\pi} \colon \var{X} \to \var{Y}$ be a projective crepant birational morphism between normal projective canonical surfaces over $k$.
Choose an ample line bundle $\var{A}$ on $\var{Y}$.
Suppose that $X$ is a flat projective $W(k)$-lift of $\var{X}$ and that $\var{\pi}^*\var{A}$ lifts to a line bundle $M$ on $X$.
Then there is a projective crepant birational morphism $\pi \colon X \to Y$ whose special fiber is $\var{\pi}$.
%\sout{The scheme $Y$ is normal and Gorenstein, flat and projective over $W(k)$, and $R\pi_{*}\mcalO_{X}\simeq\mcalO_{Y}$.}
Furthermore, $X$ is lim-perfectoid split if and only if $Y$ is lim-perfectoid split.
\end{corollary}

\begin{proof}
Canonical surfaces are Gorenstein and have rational singularities, so $R\var{\pi}_*\mcalO_{\var{X}}\simeq\mcalO_{\var{Y}}$.
Normality and the Gorenstein property lift across the nonzerodivisor $p$, and hence hold on $X$ near its special fiber.
Since these loci are open, properness shows that $X$ is normal and Gorenstein everywhere.
Moreover, $X$ is integral, since its special fiber is integral.

Put $B=H^0(X,\mcalO_X)$.
The exact sequence defined by multiplication by $p$ gives an injection $B/pB\hookrightarrow H^0(\var{X},\mcalO_{\var{X}})=k$.
Constants make this injection surjective, so Nakayama's lemma and $p$-torsion-freeness give $B=V$.

The projection formula, Serre vanishing and $R\overline{\pi}_*\cO_{\overline{X}}=\cO_{\overline{Y}}$ give
\[
H^1(\var{X},(M|_{\var{X}})^{\otimes n})
 =H^1(\var{Y},\var{A}^{\otimes n})=0
\qquad(n\gg0).
\]
Thus by cohomology and base change we have
%\sout{multiplication by $p$ is surjective on the finite $W(k)$-module $H^1(X,M^{\otimes n})$, which vanishes by Nakayama's lemma.
%Consequently,}
$H^1(X,M^{\otimes n})=0$ and 
\[
H^0(X,M^{\otimes n})/pH^0(X,M^{\otimes n})
 \simeq H^0(\var{X},\overline{\pi}^*\var{A}^{\otimes n})
\qquad(n\gg0).
\]

% \sout{Choose $a>0$ sufficiently large that this holds for every positive multiple of $a$ and that $\var{A}^{\otimes a}$ is globally generated.
% Lifting a generating set of its sections shows that $M^{\otimes a}$ is generated along the special fiber.
% The cokernel of evaluation has closed support disjoint from the special fiber, so it vanishes by properness.}
The surjectivity of this restriction for sufficiently large $n$ also implies that $M$ is semiample.
Therefore,
\[
R\defeq \bigoplus_{n\geq0}H^0(X,M^{\otimes n})
\]
is a finitely generated graded $W(k)$-algebra.
Put
\[
\pi\colon X\to Y\defeq \Proj R.
\]
Then $\pi$ is projective.

Every graded piece of $R$ is $p$-torsion free, so $Y$ is flat over $W(k)$.
The preceding base-change isomorphisms, including degree zero, identify the reduction of a sufficiently high Veronese subalgebra of $R$ with the corresponding Veronese subalgebra of the section ring of $\var{A}$.
Hence $Y_k\simeq\var{Y}$ and $\pi_k=\var{\pi}$ under this identification.
As for $X$, deformation across $p$ and properness show that $Y$ is integral, normal and Gorenstein.

Choose an open subset $U\subseteq Y$ with $U_k\neq\varnothing$ such that $\pi_k$ is an isomorphism over $U_k$.
Since $\pi$ is proper and $X$ and $Y$ are flat over $V$, after shrinking $U$ around $U_k$, the morphism $\pi$ is an isomorphism over $U$.
In particular, $\pi$ is birational.
Since $Y$ is normal, we have $\pi_*\cO_X=\cO_Y$.

Let $j\colon\var{Y}\hookrightarrow Y$ be the closed immersion.
Applying $R\pi_*$ to the exact sequence defined by multiplication by $p$ gives the distinguished triangle
\[
R\pi_*\mcalO_X
 \xrightarrow{\cdot p}
R\pi_*\mcalO_X
 \to
j_*R\var{\pi}_*\mcalO_{\var{X}}
 \to
(R\pi_*\mcalO_X)[1].
\]
Since $R\var{\pi}_*\mcalO_{\var{X}}\simeq\mcalO_{\var{Y}}$, multiplication by $p$ is surjective on $R^i\pi_*\mcalO_X$ for every $i>0$.
These sheaves are coherent, so Nakayama's lemma makes them vanish along $Y_k$.
Their supports are closed and proper over $W(k)$, hence empty.
We have proved $R\pi_*\mcalO_X\simeq\mcalO_Y$.

Take canonical divisors $K_{Y}$ and $K_X$ on $Y$ and $X$, respectively, with $\pi_*K_X=K_Y$.
Since $\pi_k$ is crepant, we have $\pi^*K_{Y}\equiv K_{X}$.  Therefore by the negativity lemma, we have $\pi^*K_Y=K_X$ as desired.

% Finally, let $Z\subset Y$ be the reduced closed locus of points over which $\pi$ is an isomorphism, and put $E=(X\times_Y Z)_{\mathrm{red}}$.
% Then $Z$ is finite over $W(k)$ by the normality of $Y$.
% The equality $R\pi_*\mcalO_X\simeq\mcalO_Y$ is compatible with passage to the geometric generic and special fibers.
It follows from \Cref{birational-descent} that $X$ is lim-perfectoid split if and only if $Y$ is lim-perfectoid split.
\end{proof}

\section{Lim-perfectoid splitting for lifts of surfaces}
In this section, we fix an algebraically closed field $k$ of characteristic $p>0$.
\subsection{Lifts of Du Val del Pezzo surfaces}

\begin{proposition}\label{classification-dP}
Let $S$ be a Du Val del Pezzo surface over $k$.
If $S$ is not globally $F$-regular, then $d \defeq K_S^2\leq4$.
For any Du Val del Pezzo surface with \(d \leq 4\), the anticanonical model and the weights and relation degrees of its anticanonical ring are as follows:

\[
\begin{array}{c|c}
d&\Proj \bigoplus_{n\geq0}H^0(S,-nK_S)\\\hline
1&S_6\subset\setP_k(1,1,2,3),\\
2&S_4\subset\setP_k(1,1,1,2),\\
3&S_3\subset\setP_k^3,\\
4&S_{2,2}\subset\setP_k^4.
\end{array}
\]

\end{proposition}

\begin{proof}
The first assertion follows from \cite[Theorem~A]{KT25}, which also gives the list of pairs of degree and characteristic in which $S$ can fail to be globally $F$-regular as:
\[
(d,p)\in\{(4,2),(3,2),(3,3),(2,2),(2,3),(1,2),(1,3),(1,5)\}.
\]
The presentations follow from \cite[Proposition~2.14 and Theorem~2.15]{BT22delPezzo}.
\end{proof}

\begin{lemma}\label{lem:lift-delPezzo-cone}
Let $X$ be a flat projective $W(k)$-lift of a Du Val del Pezzo surface $S$ over $k$.  Then $\omega_{X/W(k)}^{-1}$ is relatively ample and if $R=\bigoplus_{n\geq0}H^0(X,\omega_{X/W(k)}^{-n})$, then we have
\begin{equation*}
    R/pR\simeq\bigoplus_{n\geq0}H^0(S,-nK_S).
\end{equation*}
If $K_S^2\leq4$, then $R$ is a homogeneous complete intersection with the weights and equation degrees in \Cref{classification-dP}.
Moreover, $R$ is quasi-$F$-split in the sense of \cite{Yoshikawa25v7}.
\end{lemma}

\begin{proof}
The Gorenstein property of $S$ and flatness imply that $\omega_{X/W(k)}$ is a line bundle with restriction $\omega_S$.
Relative ampleness follows from that of $-K_S$.
By \cite[Proposition~2.10(2),(4)]{BT22delPezzo}, we have $H^1(S,-nK_S)=0$ for every $n\geq0$.
Thus reduction of sections commutes with the special fiber, by multiplication by $p$ and Nakayama's lemma.
%The same argument in degree zero shows $H^0(X,\mcalO_X)=W(k)$.
The complete-intersection assertion now follows from \Cref{classification-dP,lem:lift-section-CI}.
By \cite[Theorem~4.3]{OTY25}, $X$ is quasi-$F$-split.
The cone correspondence \cite[Theorem~3.12]{OTY25} implies that $R$ is quasi-$F$-split.
\end{proof}

\begin{theorem}\label{perfectoid-split-Du-Val-dP}
Every flat projective $W(k)$-lift of a Du Val del Pezzo surface over $k$ is lim-perfectoid split.
\end{theorem}

\begin{proof}
Let $S$ be a Du Val del Pezzo surface over $k$ and let $R$ be the anticanonical ring in \Cref{lem:lift-delPezzo-cone}.
If $S$ is not globally $F$-regular, then $K_S^2\leq4$ by \Cref{classification-dP}.
In this case, \Cref{lem:lift-delPezzo-cone} shows that $R$ is a $p$-torsion-free homogeneous complete intersection and is quasi-$F$-split.
Quasi-$F$-splitting of $R$ passes to $\widehat{R}$ and to its localizations.
By \cite[Theorem~5.7]{Yoshikawa25v7} and \cite[Lemma~4.10]{bhatt2024Perfectoid}, $\widehat{R}$ is perfectoid pure. 
By \Cref{prop:lim-perfectoid-pure-proj-lim-split}, $\Proj(R)$ is lim-perfectoid split.

%Thus \Cref{lem:ci-cone-splitting} gives the assertion.

Suppose now that $S$ is globally $F$-regular.
Then every lift of $S$ is globally $+$-regular by \cite{BMPSTWW23}*{Corollary~7.5}.
In particular, every lift of $S$ is lim-perfectoid split, as desired.
\end{proof}

\begin{theorem}[\Cref{intro:weak-dP}]\label{weak-dp}
Every flat projective $W(k)$-lift of a smooth weak del Pezzo surface over $k$ is lim-perfectoid split.
\end{theorem}

\begin{proof}
Let $\var{X}$ be a smooth weak del Pezzo surface over $k$ and let $X$ be a flat projective $W(k)$-lift of $\var{X}$.
Let $\var{\mu}\colon\var{X}\to\var{Y}$ be its anticanonical contraction.
The surface $\var{Y}$ is a Du Val del Pezzo surface and $\var{\mu}$ is crepant, as recalled in \cite[Section~2.1.2]{KT25}.
The pullback of the ample line bundle $\omega_{\var{Y}}^{-1}$ is $\omega_{\var{X}}^{-1}$ and therefore lifts to $\omega_{X/W(k)}^{-1}$.
Applying \Cref{composition-birational} gives a projective crepant birational morphism $\mu\colon X\to Y$ lifting $\var{\mu}$.
The target $Y$ is a flat projective $W(k)$-lift of $\var{Y}$, so it is lim-perfectoid split by \Cref{perfectoid-split-Du-Val-dP}.
The equivalence in \Cref{composition-birational} proves the assertion for $X$.
\end{proof}

The following example shows that a lift of a smooth weak del Pezzo surface need not be globally \(+\)-regular.

\begin{example}\label{ex:non-BCM-RDP-del-Pezzo-lift}
Let $k$ be an algebraically closed field of characteristic $2$.
Consider
\[
  X
  =
  V(tz^2+xyz+x^2y+xy^2-4txy)
  \subseteq \setP^3_{W(k)}.
\]

The completed local ring of the special fiber at $P=[0:0:0:1]$ is a rational double point of type $D^1_4$, and one can show that the naive lift
\[
R' \defeq W(k)[[x,y,z]]/(z^2+xyz+x^2y+xy^2)
\]
of its defining equation in Artin's classification is BCM-regular.
%Indeed, we consider the homomorphisms
%\[
%R' \xrightarrow{f} B \defeq V[[a,b,c,d]]/(a^2+b^2c+bc^2+abcd) \twoheadrightarrow B/dB\simeq S \defeq V[[a,b,c]]/(a^2+b^2c+bc^2),
%\]
%where $f$ is defined by
%\[
%x \mapsto bd^2,\quad y \mapsto cd^2, \quad z \mapsto ad^3. 
%\]
%It follows from \cite{Yoshikawa25v7}*{Theorem~6.3} that $S$ is BCM-regular since $S$ is a graded ring, $S/pS$ has isolated singularity, and $S/pS$ is quasi-$F$-split.
%By \cite{MaSchwede2021}*{Theorem~6.27}, $B$ is also BCM-regular.

%We claim that $f$ splits as an $R'$-module homomorphism.
%Assign weights
%\[
%  \operatorname{wt}(a)=3,\qquad
%  \operatorname{wt}(b)=\operatorname{wt}(c)=2,\qquad
%  \operatorname{wt}(d)=-1,
%\]
%with elements of $V$ having weight zero.
%The defining equation of $B$ is homogeneous of weight $6$.
%Moreover, every element of $B$ has a unique expression
%\[
%  F(b,c,d)+aG(b,c,d),
%  \qquad F,G\in V[[b,c,d]].
%\]
%Thus projection onto the monomials of weight zero defines an $V$-linear map $\pi_0:B\to B$ whose image is
%\[
%  V[[bd^2,cd^2]]
%  \oplus ad^3V[[bd^2,cd^2]].
%\]
%The map $f$ identifies
%\[
%  R'=V[[x,y]]\oplus zV[[x,y]]
%\]
%with this image.
%Since the defining relation is homogeneous and $f(R')$ has
%weight zero, $\pi_0$ is $R'$-linear.
%Consequently, $f^{-1}\circ\pi_0$ is an $R'$-linear retraction
%of $f$, so $f$ is pure.
%By the proof of \cite{MSTWW}*{Theorem~A.5}, the ring $R'$ is also BCM-regular.

We show that adding the term $-4xy$ to the defining equation of $R'$ produces a lift of the singularity that is not a splinter, and hence not BCM-regular.
Homogenizing the modified equation gives the cubic surface $X$ above, thereby realizing this local construction on a projective lift of a Du Val del Pezzo surface.
Finally, a projective crepant simultaneous resolution of $X$ yields a lift of a smooth weak del Pezzo surface that is not globally $+$-regular.

% \todo{Joe: I commented out the calculation and left just the explanation with "one can show".}

% Then $X$ is a flat projective lift of a Du Val del Pezzo surface, but it is not globally-$+$-regular.
% More strongly, it is not locally a splinter.

We first check that \(\overline{X}\) is Du Val del Pezzo.
Put
\[
  G \defeq tz^2+xyz+x^2y+xy^2-4txy.
\]
The partial derivatives of $\overline G$ are
\[
  \overline G_t=z^2,\qquad
  \overline G_x=yz+y^2,\qquad
  \overline G_y=xz+x^2,\qquad
  \overline G_z=xy.
\]
Thus, the closed fiber $\var{X}$ has the unique singular point $[0:0:0:1]$ and $\var{X}$ is a Du Val del Pezzo surface.

We now prove that the completed local ring
\[
  R=\widehat{\mcalO}_{X,P}
   =W(k)[[x,y,z]]/(z^2+xyz+x^2y+xy^2-4xy)
\]
is not a splinter. 
Put $A=W(k)[[x,y]]$ and consider
\[
  T=A[u,v]/(u^2+xu+x,\ v^2+yv+y).
\]
This is a finite free $A$-algebra with basis $1,u,v,uv$.
It is complete local, and its defining equations give
\[
  x=-\frac{u^2}{1+u},\qquad
  y=-\frac{v^2}{1+v}.
\]
Consequently $T\simeq W(k)[[u,v]]$, so $T$ is a regular local domain.

Set $Z \defeq 2uv+xv+yu$. The polynomial identity
\[
\begin{aligned}
  Z^2+xyZ+x^2y+xy^2-4xy
  &=(y+2v)^2(u^2+xu+x)\\
  &\quad +(x^2-4x)(v^2+yv+y)
\end{aligned}
\]
defines a finite homomorphism
\[
  R\to T,\qquad z\longmapsto 2uv+xv+yu.
\]
It is injective: since $R$ is free over $A$ with basis $1,z$,
the image of $a+bz$ has $uv$-coefficient $2b$, and hence can
vanish only if $a=b=0$.

For the parameter ideal $I=(2,x,y)R$, we have
\[
  R/I\simeq k[z]/(z^2),\qquad
  z\notin I,\qquad z\in IT.
\]
In particular, $R\to T$ does not split, so $R$ is not a splinter.

Next, we construct a projective crepant simultaneous resolution
\[
  \pi:Y\to X.
\]

The singularities of $X$ are four $W(k)$-sections given by $S_1=[0:0:0:1]$, $S_2=[0:4:0:1]$, $S_3=[4:0:0:1]$ and $S_4=[4:4:-8:1]$, which all reduce to the single closed point $[0:0:0:1]$ on the special fiber.

Blow up the ideal sheaf of the line $(x,z)$, which contains the first two singular sections.
On the affine chart $t=1$, the chart $z=xa$ has equation
\[
  F \defeq x(a^2+ay+y)+y^2-4y=0.
\]
Its special fiber has a unique singular point
$Q=(x,y,a)=(0,0,0)$.
The other chart, given by $x=zb$, has equation
\[
  z(1+by+b^2y)+by(y-4)=0,
\]
and its special fiber is smooth.
The center is Cartier in a neighborhood of every point of the special fiber other than \(P\). Hence the blow-up is an isomorphism over \(\var X\setminus\{P\}\).

At this point $S_1$ and $S_2$ are resolved. The birational transforms of $S_3$ and $S_4$ both reduce to $Q$.
Near $Q$, the element $1+a$ is invertible. Set
\[
\begin{aligned}
  \alpha&=(1+a)y+a^2,\\
  \beta&=a^2-(1+a)\bigl(y+x(1+a)-4\bigr).
\end{aligned}
\]
This is an invertible change of coordinates after inverting $1+a$,
and the identity
\[
  \alpha\beta-a^2(a+2)^2=-(1+a)^2F
\]
identifies the equation with
\[
  \alpha\beta=a^2(a+2)^2.
\]
Blow up successively the ideals
\[
  (\alpha,a),\qquad
  (\alpha_1,a),\qquad
  (\alpha_2,a+2).
\]
On the charts where the resolution continues, the equations are
\[
\begin{aligned}
  \alpha=a\alpha_1
  &\quad\to\quad
  \alpha_1\beta=a(a+2)^2,\\
  \alpha_1=a\alpha_2
  &\quad\to\quad
  \alpha_2\beta=(a+2)^2,\\
  \alpha_2=(a+2)\alpha_3
  &\quad\to\quad
  \alpha_3\beta=a+2.
\end{aligned}
\]
The last chart is smooth over $W(k)$, since $a$ can be eliminated.
Each complementary chart is also smooth over $W(k)$: substituting $a=\alpha s$, $a=\alpha_1s$, or $a+2=\alpha_2s$, respectively, allows one to eliminate $\beta$.

The resulting projective birational morphism is denoted by $\pi \colon Y \to X$.
Since it is a lift of minimal resolution of $\var{X}$, which is a Du Val del Pezzo surface, $\pi$ is a crepant resolution by the proof of \Cref{composition-birational}.
Since $X$ is not globally $+$-regular, neither is $Y$ (\cite{BMPSTWW23}*{Proposition~6.19}).
\end{example}

\subsection{Lifts of K3 surfaces}

\begin{theorem}[\Cref{intro:K3}]\label{thm:K3-Cartier-CI-lift}

Let \(\var X\) be a K3 surface of finite Artin--Mazur height, and let \(\var{\mu}\colon\var X\to\var Y\) be a crepant resolution of a normal projective surface.
%, and let $\var{\mu}\colon\var{X}\to\var{Y}$ be a crepant minimal resolution of a normal projective surface.
Suppose that $\var{A}$ is an ample line bundle on $\var{Y}$ whose full section ring $\var{R}\defeq \bigoplus_{n\geq0}H^0(\var{Y},\var{A}^{\otimes n})$ is a homogeneous complete intersection over $k$.
% Let $X$ be a flat projective $W(k)$-lift of $\var{X}$ on which $\var{\mu}^*\var{A}$ lifts to a line bundle $M$.
% Then $X$ is lim-perfectoid split.
% In particular, the following hold.
Then the following hold.
\begin{enumerate}
\item If $\var{X}$ is ordinary, its canonical lift is lim-perfectoid split.
\item If $p>2$, there exists a flat projective $W(k)$-lift of $\var{X}$ that is lim-perfectoid split.% and preserves its entire Picard group.
\end{enumerate}
\end{theorem}

\begin{proof}
In both cases, $\var{X}$ has a flat projective $W(k)$-lift $X$ such that $\var{\mu}^*\var{A}$ lifts to a line bundle $M$.
Indeed, for an ordinary K3 surface, the canonical lift is projective and its Picard specialization map is an isomorphism by \cite[Proposition~1.8 and Corollary~1.9]{TaelmanOrdinaryK3}.
For a finite-height K3 surface in characteristic $p>2$, \cite[Corollary~4.2]{LM18} gives a smooth projective lift over $W(k)$ with an isomorphism on Picard groups.

Thus, fix such a lift $X$ and a line bundle $M$.
The normal surface $\var{Y}$ has rational double points, because it has a crepant resolution.
Consequently, $R\var{\mu}_*\mcalO_{\var{X}}\simeq\mcalO_{\var{Y}}$.
The full section ring $\var{R}$ is Cohen--Macaulay of dimension three, so the graded local cohomology description of sheaf cohomology gives $H^1(\var{Y},\var{A}^{\otimes n})=0$ for every integer $n$.
The projection formula therefore gives
\[
H^1(\var{X},(\var{\mu}^*\var{A})^{\otimes n})
 =H^1(\var{Y},\var{A}^{\otimes n})=0
\qquad(n\geq0).
\]
Apply \Cref{lem:lift-section-CI} to $M$ to obtain a homogeneous complete-intersection presentation of $R\defeq R(X,M)$ over $W(k)$ with $R/pR\simeq\var{R}$.

\Cref{composition-birational} constructs a projective crepant birational morphism $\mu\colon X\to Y\defeq \Proj R$ whose special fiber is $\var{\mu}$.
By \cite[Theorem~4.5]{Yobuko}, finite Artin--Mazur height makes $\var{X}$ quasi-$F$-split.
The birational descent statement \cite[Proposition~3.46]{KTTWYY-I} applies to $\var{\mu}$.
Hence $\var{Y}$ is quasi-$F$-split.
Applying \cite[Theorem~7.16 and Notation~7.7]{KTTWYY-II} and \cite[Proposition~2.11]{kty}, $\var{R}$ is quasi-$F$-split.
By \cite[Theorem~5.7]{Yoshikawa25v7} and \cite[Lemma~4.10]{bhatt2024Perfectoid}, $\widehat{R}$ is perfectoid pure, and so by \Cref{prop:lim-perfectoid-pure-proj-lim-split},
%Thus \Cref{lem:ci-cone-splitting} proves that 
$Y$ is lim-perfectoid split.
Consequently, $X$ is lim-perfectoid split by \Cref{birational-descent}.

\end{proof}

\begin{corollary}\label{Kummer}
We assume $p>2$.
Let $\var A$ be a principally polarized abelian surface over $k$ of $p$-rank at least one. 
Then the Kummer surface
$\operatorname{Km}(\var A)$ has a flat projective lim-perfectoid split
$W(k)$-lift. 
If $\operatorname{Km}(\var A)$ is ordinary, its canonical
lift is lim-perfectoid split.
\end{corollary}

\begin{proof}
Let $\var{X}=\operatorname{Km}(\var{A})$.
By \cite[Lemma~6.2 and Example~6.4]{vanDerGeerKatsura2003}, the $p$-rank assumption implies that $\var{X}$ has  Artin-Mazur height $1$ or $2$.
% First, we take a lift pf polarized Abelian scheme $(A,\Theta)$ of $\var{A}$ as follows.
% In the first case, lifting a squarefree degree-five hyperelliptic equation gives a smooth projective genus-two curve $C/V$ with a Weierstrass section; let $(A,\Theta)$ be its relative Jacobian with the associated symmetric theta divisor.
% In the second case, choose Weierstrass lifts $E_i/V$ of the two elliptic curves and take $A=E_1\times_VE_2$ with its product theta divisor $\Theta$.
By \cite[Theorem~1.3]{HoweNartRitzenthaler2009}, $\var{A}$ is either a genus-two Jacobian or a product of elliptic curves.
In the first case, let $\Theta$ be the associated symmetric theta divisor.
In the second case, let $\Theta$ be the product theta divisor.
Put $q\colon \var{A}\to \var{Y}=\var{A}/[-1]$.
The square of the normalized symmetric linearization on $\mcalO_{\var{A}}(\Theta)$ has trivial stabilizer action, so $\mcalO_{\var{A}}(2\Theta)$ descends to an ample line bundle $\var{H}$ on $\var{Y}$ by \cite[Theorem~10.3]{AlperGoodModuli2013}.

We check that the full section ring of $\var{H}$ is a complete intersection.
In the Jacobian case, 
%\cite[Section~2]{MullerKummer2010}
\textcolor{blue}{\cite[Section 3.1]{CasselsFlynn1996}}
%more original reference, Muller states that he is only doing p=2.
identifies $(\var{Y},\var{H})$ with a quartic hypersurface in $\setP^3_k$ and its hyperplane bundle.
The hypersurface exact sequence therefore gives $R(\var{Y},\var{H})\simeq k[x_0,x_1,x_2,x_3]/(\var F_4)$.
In the product case, the double covers $\var E_i\to\setP^1_k$ induce a double cover $\rho\colon\var{Y}\to Q=\setP^1_k\times\setP^1_k$ with algebra $\rho_*\mcalO_{\var{Y}}=\mcalO_Q\oplus\mcalO_Q(-2,-2)$, whose multiplication is given by the product of the two branch quartics.
The descended line bundle is $\var{H}=\rho^*\mcalO_Q(1,1)$, and the Segre coordinate ring gives
\[
R(\var{Y},\var{H})
\simeq k[x_0,x_1,x_2,x_3,z]/(q_2,z^2-F_4),
\qquad \deg x_i=1,\quad \deg z=2,
\]
where $q_2$ defines the Segre quadric and $F_4$ represents the branch section.
Thus $\var{H}$ is an ample line bundle whose full section ring is a homogeneous complete intersection in both cases.

Applying \Cref{thm:K3-Cartier-CI-lift}, we obtain the desired result.
\end{proof}

The following example gives a lim-perfectoid split lift \(X\) of a K3 surface such that \(R(X,L)\) is not a homogeneous complete intersection for any relatively ample line bundle \(L\) on \(X\).

\begin{example}
\label{ex:double-plane-non-ci}
By \cite[Section~3.4 and Proposition~3.4]{Roulleau2022}, together with
\cite[Theorem~1.1 and Remarks~1.3--1.4]{MaulikPoonen2012},
we can choose a K3 surface $S$ over a number field $K$ which is the
minimal resolution of a double plane branched along a sextic with
exactly two nodes, such that
\[
\operatorname{Pic}(S_{\setC})
 =\setZ H\oplus\setZ E_1\oplus\setZ E_2,
\qquad
H^2=2,\quad E_i^2=-2,\quad
H\cdot E_i=E_1\cdot E_2=0.
\]
Here $H$ is the pullback of a line, $E_1,E_2$ are the exceptional curves,
and $H-E_1-E_2$ is represented by an effective curve.

For any ample line bundle $L=aH-bE_1-cE_2$ on $S_{\setC}$,
intersection with these three curves gives
$b,c\geq1$ and $a\geq b+c+1$. Hence
\[
L^2=2(a^2-b^2-c^2)
 \geq4bc+4b+4c+2\geq14.
\]
Writing $d=L^2/2$, Riemann--Roch and Kodaira vanishing give
\[
\operatorname{Hilb}_{R(S_{\setC},L)}(t)
 =\frac{(1+t)(1+(d-2)t+t^2)}{(1-t)^3}.
\]
Since $d\geq7$, this rational function has a zero outside the unit circle.
On the other hand, the Hilbert series of a positively graded homogeneous complete intersection has the form $\prod_j(1-t^{b_j})/\prod_i(1-t^{a_i})$, whose zeros are roots of unity.
Thus $R(S_{\setC},L)$ is not a homogeneous complete intersection
for any ample $L$.

After replacing $K$ by a finite extension, \cite[Theorem~0.1]{Bogomolov-Zarhin} gives a density-one set
$\Sigma$ of finite places at which $S$ has ordinary good reduction.
Discarding finitely many places, including those above \(2\), we may assume that $K$ is unramified at these places, and that the double-plane resolution extends to a projective model with smooth source and with each special fiber again resolving exactly two ordinary double points.

Fix $v\in\Sigma$, and let $k$ be an algebraic closure of $\kappa(v)$.
Base change of this model gives
\[
\mu\colon X\to Y,
\qquad
\var{\mu}\colon\var{X}\to\var{Y},
\]
where $X$ is smooth and projective over $W(k)$, $\var{X}$ is ordinary,
and
\[
\var{Y}
 =\{w^2-\var{f}_6(x_0,x_1,x_2)=0\}
 \subset\setP_k(1,1,1,3).
\]
The surface $\var{Y}$ avoids the singular vertex, so
$\var{A}\defeq \mcalO_{\var{Y}}(1)$ is an ample line bundle.
The double-cover description gives
\[
R(\var{Y},\var{A})
 \simeq k[x_0,x_1,x_2,w]/(w^2-\var{f}_6),
\qquad
\deg x_i=1,\quad\deg w=3.
\]
Moreover, $\var{\mu}^*\var{A}$ lifts to $\mu^*\mcalO_Y(1)$.
The proof of \Cref{thm:K3-Cartier-CI-lift} therefore applies to this
lift and shows that $X$ is lim-perfectoid split.

Finally, the geometric generic fiber of $X$ has no homogeneous complete intersection ample section rings.
In particular, $X$ is not a relative complete intersection in any projective space over $W(k)$.
\end{example}

% \bibliographystyle{amsalpha}
% \bibliography{IWY-bibliography}

\end{document}